\documentclass[12pt]{article}
\usepackage{amsmath}
\usepackage{amssymb}
\usepackage{amsfonts}
\usepackage{amsthm}
\RequirePackage[russian, english]{babel}

\usepackage{amsbib}

\newcommand{\ZZ}{{\Bbb Z}}
\newcommand{\NN}{{\Bbb N}}

\newcommand{\eps}{\epsilon}

\DeclareMathOperator{\mes}{mes\,}

\theoremstyle{theorem}
\newtheorem*{theorem}{Theorem}
\newtheorem{lemma}{Lemma}
\newtheorem{corollary}{Corollary}
\theoremstyle{remark}

\title{On Character Sums of the Form $\chi(ax+by+c)$}
\author{Andrey Illarionov, Narek Oganisyan (HSE University, Moscow)}

\begin{document}
\maketitle
\abstract{
Let \(p\) be an odd prime, \(x_0,y_0,a,b,c\in\ZZ\), \(A,B\in[2,p)\cap\ZZ\),  and
\mbox{\(a,b\not\equiv0\pmod p\)}. Let \(\chi\) be a nonprincipal character modulo \(p\).
We obtain some nontrivial bounds for the sum
$$
  \sum_{x_0\le x<x_0+A}\;\sum_{y_0\le y<y_0+B}
       \chi(ax+by+c).
$$
}


{\bf AMS:}  11L40

\section{Main result}

Let \(p\) be an odd prime, \(x_0,y_0,a,b,c\in\ZZ\), \(A,B\in[2,p)\cap\ZZ\),  and
\mbox{\(a,b\not\equiv0\pmod p\)}. Let \(\chi\) be a nonprincipal character modulo \(p\). We will consider the sum
$$
  W_\chi
  = W_\chi(A,B,p,x_0,y_0,c)
  = \sum_{x_0\le x<x_0+A}\;\sum_{y_0\le y<y_0+B}
       \chi(ax+by+c).
$$
It's well-known that \(\lvert W_\chi\rvert\le\sqrt{pAB}\) (see, for example, \cite{vinogradov}). Using famous Burgess's inequality
(see \cite{kerr})
\[
  \left|\sum_{x_0\le x<x_0+A}\chi(x)\right|
  \ll p^{(r+1)/(4r^2)}A^{1-1/r}(\ln p)^{1/(4r)},
  \qquad r\in\mathbb Z\cap[2,+\infty),
\]
we have
\begin{equation}
\label{1}
    |W_\chi|
    \ll \min\bigl\{A^{1-1/r}B,\,AB^{1-1/r}\bigr\}
       p^{(r+1)/(4r^2)}(\ln p)^{1/(4r)}\le (AB)^{1-\frac1{2r}}
       p^{(r+1)/(4r^2)}(\ln p)^{1/(4r)}.
\end{equation}
By Minkowski's convex body theorem there exists a point \((u,v)\in\ZZ^2\) such that
\begin{gather}
      b u\equiv av\pmod p,\quad \gcd(u,v)=1,
      \label{2}
    \\
    1\le |u|\le\sqrt{A^{-1}B}\,p^{1/2},
    \quad
    1\le |v|\le\sqrt{AB^{-1}}\,p^{1/2}.
    \label{2.1}
\end{gather}
Let $q_1 =q_1(a b^{-1},p)=\max |uv|$, where the maximum is taken over all \((u,v)\in\ZZ^2\) satisfying \eqref{2}, \eqref{2.1}.
We also define $q=q(ab^{-1},p) = \max |uv|$, where the maximum is taken over all \((u,v)\in\mathbb Z^2\) satisfying \eqref{2}, and
\begin{equation}
1\le |u|\le\sqrt{A^{-1}B} p^{3/4} (\ln p)^{-1/2},\quad
    1\le |v|\le\sqrt{AB^{-1}} p^{3/4} (\ln p)^{-1/2}.
    \label{2.2}
\end{equation}
Put
\[
  M=M(a b^{-1},p)=\frac{p}{q},\quad M_1=M_1(a b^{-1},p)=\frac{p}{q_1}.
\]
Our main result is the following theorem.

\begin{theorem}
Let \(r\in\ZZ\), $r\ge 2$. Then
\begin{eqnarray}
      W_\chi   &\ll&     \frac{(AB)^{1-1/(2r)} M^{1/(2r)}}
           {p^{(r-1)/(4r^2)}}
       (\ln p)^{1/(4r)}
      +p^{1/4}(AB)^{1/2}(\ln p)^{1/2}
      +p^{1/2}(\ln p)^2.
    \label{3}
\\
    W_\chi &\ll& (M_1 A B)^{1/2} \ln p + p^{1/2} (\ln p)^2.
\label{3.1}
\end{eqnarray}
\end{theorem}

Let us make a few remarks.
\begin{enumerate}
\item Estimate \eqref{3} is better than trivial $|W_\chi|\le AB$ if $AB > p^{1/2+\eps}$, $M \le AB p^{1/2 - 1/(2r)-\eps}$.

\item Bound \eqref{1} is non-trivial if $AB > p^{1/2}$.
If $AB > p^{1/2 + 1/(2r) -1/(2r^2) +\eps}$, then \eqref{1} is worse than~\eqref{3}.

\item If $M_1\le \sqrt p$, then estimate \eqref{3.1} is stronger than \eqref{3}.

\item Let $A, B < p/2$, $c=0$. Then from \eqref{low} it follows that
$$
\forall p\ge p_0 \quad
    \max_{\chi\neq \chi_0} \max_{a\in \ZZ_p^*} |W_\chi| \gg \sqrt{AB},
$$
where $\chi_0$ is the principal character modulo $p$.

\item Let $d\equiv a b^{-1} \pmod p$ and $d/p=[t_0;t_1,\ldots,t_\ell]$ be the continued fraction expansion. Put \( M_* = M_*(d/p)=\max\{t_1,\ldots,t_\ell\}\).
It is well-known (see \cite[Lemma~5]{korobov1963}) that
\[
  \min\bigl\{|uv|\colon (u,v)\in\mathbb Z^2,\
       u\equiv dv\pmod p,\ |u|,|v|\ge1\bigr\}
  \asymp \frac{p}{M_*}.
\]
Thus \(M \le M_1\ll M_*\). We also note that (see, for example,\cite{korobov1963})
\[
  \#\bigl\{d\in\mathbb Z_p^*\colon M_*(d/p)\ge \lambda\ln p\bigr\}
  \ll \frac{p}{\lambda}.
\]
So \(M_*(d/p)\ll(\ln p)^2\) for almost all \(d\in\mathbb Z_p^*\).

\item From \cite[Chapter~1, \S~10]{korobov1989} it follows that $ |W_\chi|\ll p^{1/2}M_*$. This bound can be sharper than
\eqref{3} if $p^{1/2}M_*^2<AB$ or $M_*^{1-1/(2r)} p^{1/2+(r-1)/(4r^2)}
    <(AB)^{1-2/r}$, that is, when \(M_*\) is small.
\end{enumerate}

\section{The proof of the theorem}

By the multiplicativity of characters, it suffices to prove
the theorem under the assumption \(\gcd(a,b)=1\).
From this point on, we assume throughout that \(\gcd(a,b)=1\).

We say that a sequence \((a_k)_{k=n}^m\) has \(\ell\) intervals of monotonicity if \([n,m]=I_1\cup I_2\cup\cdots\cup I_\ell\), where \(I_j\) are intervals, \(I_j\cap I_i=\varnothing\) for \(i\ne j\), and
the sequence \((a_k)_{k\in I_i}\) is monotone for each \(i\).

\begin{lemma}\label{l1}
Suppose that \((a_k)_{k=n}^m\subset\mathbb R\), \((b_k)_{k=n}^m\subset\mathbb C\), and  \((a_k)_{k=n}^m\)
has at most \(\ell\) intervals of monotonicity. Then
\[
  \left|\sum_{k=n}^{m}a_kb_k\right|
  \le 3\ell\,\|a\|_\infty\|B\|_\infty,
\]
where
\[
  \|a\|_\infty=\max_{n\le k\le m}|a_k|,
  \qquad
  \|B\|_\infty=\max_{n\le  k\le m}|b_n+\cdots+b_k|.
\]
\end{lemma}

\begin{proof}
Without loss of generality, we can assume that \(\ell=1\).
Using summation by parts, we have
\[
  \sum_{k=n}^m a_kb_k
  =a_mB_m-\sum_{k=n}^{m-1}(a_{k+1}-a_k)B_k,
  \qquad B_k=b_n+\cdots+b_k.
\]
Since \((a_k)\) is monotone,
\[
  \begin{aligned}
    \left|\sum_{k=n}^{m-1}(a_{k+1}-a_k)B_k\right|
    &\le \|B\|_\infty\sum_{k=n}^{m-1}|a_{k+1}-a_k|=\|B\|_\infty\left|\sum_{k=n}^{m-1}(a_{k+1}-a_k)\right|=\|B\|_\infty|a_m-a_n|\\
    &\le 2\|B\|_\infty\|a\|_\infty.
  \end{aligned}
\]
\end{proof}

\begin{lemma}
For every \(r\in\NN\), we have
\begin{equation}
\label{4}
  W_\chi  \ll   \frac{AB}{(|a|A+|b|B)^{1/r}}  p^{(r+1)/(4r^2)} (\ln p)^{1/(4r)}
  +\max\{|a|A,|b|B\}.
  \tag{4}
\end{equation}
\label{l2}
\end{lemma}

\begin{proof}
We have $ W_\chi=\sum_{n\in\mathbb Z}f(n)\chi(n+c)$, where \(f(n)\) is the number of \((x,y)\in\mathbb Z^2\) such that
\[
  ax+by=n,\qquad x_0\le x<x_0+A,\qquad y_0\le y<y_0+B.
\]
Put
\[
  T=\min\{ax_0,a(x_0+A)\}+\min\{by_0,b(y_0+B)\}.
\]
If \(x\in[x_0,x_0+A)\) and \(y\in[y_0,y_0+B)\), then
\[
  T\le ax+by\le T+|a|A+|b|B.
\]
Hence
\[
  W_\chi=\sum_{T\le n\le T+|a|A+|b|B}f(n)\chi(n+c).
\]
Clearly, \(f(n)\) is equal to the number of \(x\in\mathbb Z\) for which
\[
  ax\equiv n\pmod{|b|},\qquad x\in I_n\cap[x_0,x_0+A),
  \qquad
  I_n=I_0+\frac{n}{a}
      =\left\{t+\frac{n}{a}\colon t\in I_0\right\},
\]
where \(I_0\) is an interval that depends only on \(a,b,y_0,B\), and \(\mes I_0 = |b|\cdot |a|^{-1}B\). For example, if \(a,b>0\), then
$I_0=\bigl(-ba^{-1}(y_0+B),-by_0a^{-1}\bigr]$. Since \(\gcd(a,b)=1\), then
\[
  f(n)=|b|^{-1}J_n+O(1),\qquad J_n=\mes\bigl(I_n\cap[x_0,x_0+A)\bigr).
\]
Therefore
\[
  W_\chi=\frac1{|b|}\sum_{T\le n\le T+|a|A+|b|B}J_n\chi(n+c)
       +O(|a|A+|b|B).
\]
From the definition of \(I_n\) it follows  that the sequence \(J_n\) has at most two intervals of monotonicity. Using Lemma~\ref{l1}, we have
$$
  |W_\chi|\ll
  \frac{1}{|b|}\|J\|_\infty\|X\|_\infty+\max\{|a|A,|b|B\},
$$
where
\begin{gather*}
    \|J\|_\infty  =\max_n J_n\le \max_n \min\{\mes I_n,A\}     =\min\{\mes I_0,A\}=
      \min\left\{A,\frac{|b|B}{|a|}\right\}      =\frac1{|a|}\min\{|a|A,|b|B\},
  \\
    \|X\|_\infty
    =\max_{T\le n\le T+|a|A+|b|B}       \left|\sum_{T\le k\le n}\chi(k+c)\right|\ll (|a|A+|b|B)^{1-\frac1r}           p^{\frac{r+1}{4r^2}}\ln p.
\end{gather*}
The bound for \(\|X\|_\infty\) follows from Burgess's inequality (from the P\'olya--Vinogradov inequality for \(r=1\)). It remains to see that
\begin{gather*}
  \min\{|a|A,|b|B\}\,(|a|A+|b|B)\le 2|ab|AB
  \\
  \Longrightarrow \quad \frac{1}{|b|} \|J\|_\infty \|X\|_\infty \ll \frac{1}{|ab|} \frac{|ab| AB}{ (|a|A + |b|B)^{1/r}} p^{(r+1)/(4r^2)} (\ln p)^{1/(4r)}.
\end{gather*}

\end{proof}

Define \(e(t)=\exp(2\pi i t)\) for \(t\in\mathbb R\).

\begin{lemma}
\label{l3}
Let
$$
  S=\sum_{n\in\mathbb Z_p^*}  \left|\sum_{x_0\le x<x_0+A}e\left(\frac{axn}{p}\right)\right|   \left|\sum_{y_0\le y<y_0+B}e\left(\frac{byn}{p}\right)\right|.
$$
Then
\begin{equation}
      S\ll   \max\{A|a|,B|b|\}\ln p     +\frac{p}{|ab|}\,\ln p\,\min\{|a|A,|b|B\}+p(\ln p)^2.
\label{5}
\end{equation}
\end{lemma}
\begin{proof}
It's obvious that
$$
    an \equiv u, \quad bn \equiv v \pmod p \quad \Longleftrightarrow \quad n \equiv a^{-1} u \equiv b^{-1}v \pmod p.
$$
Hence,
\[
  S=\sum_{1\le |u|,|v|<p/2}
    \left|\sum_{x_0\le x<x_0+A}e\left(\frac{ux}{p}\right)\right|
    \left|\sum_{y_0\le y<y_0+B}e\left(\frac{vy}{p}\right)\right|
    \delta_p(bu-av),
\]
where
\[
  \delta_m(t)=
  \begin{cases}
    1,& t\equiv0\pmod m\\
    0,& \text{otherwise}
  \end{cases}.
\]
Using the standard estimate
\[
  \left|\sum_{k_0\le k<k_0+\Delta}e(\alpha k)\right|
  \le \min\left\{\Delta,\frac1{2\|\alpha\|}\right\},
\]
where \(k_0\in\mathbb Z\), \(\Delta\in\mathbb N\), and \(\|\alpha\|\)
is the distance from \(\alpha\) to the nearest integer, we get
\begin{gather*}
  S\le \sum_{1\le |u|,|v|<p/2}
        \delta_p(bu-av)\min\left\{A,\frac{p}{2|u|}\right\}
                         \min\left\{B,\frac{p}{2|v|}\right\}
     =S_1+S_2,
\\
     S_1 =     \sum_{\substack{1\le |u|,|v|<p/2\\ |bu-av|<p}}
    \delta_p(bu-av)
    \min\left\{A,\frac{p}{2|u|}\right\}
    \min\left\{B,\frac{p}{2|v|}\right\},
    \\
    S_2 =     \sum_{\substack{1\le |u|,|v|<p/2\\ |bu-av|\ge p}}
    \delta_p(bu-av)
    \min\left\{A,\frac{p}{2|u|}\right\}
    \min\left\{B,\frac{p}{2|v|}\right\}.
 \end{gather*}
 In first, we consider the sum \(S_1\). If \(bu-av\equiv0\pmod p\), \(|bu-av|<p\), then
\(bu=av\). Since \(\gcd(a,b)=1\), we have \(u=ta\) and \(v=tb\) for
some \(t\in\mathbb Z\). Thus
\begin{multline*}
    S_1
    =\sum_{1\le |t|\le\frac{p}{2}\min\{|a|^{-1},|b|^{-1}\}}
       \min\left\{A,\frac{p}{2|t||a|}\right\}
       \min\left\{B,\frac{p}{2|t||b|}\right\}={}
       \\
       {}=
       \frac1{|ab|}\sum_t
       \min\left\{A|a|,\frac{p}{2|t|}\right\}
       \min\left\{B|b|,\frac{p}{2|t|}\right\}
    \ll \frac{p}{|ab|}\min\{A|a|,B|b|\}\,\ln p.
\end{multline*}
It remains to show that
$$
    S_2\ll (A|a|+B|b|)\ln p+p(\ln p)^2.
$$
For \(U,V\in[1,+\infty)\) by \(g(U,V)\) we denote the number of pairs \((u,v)\in\mathbb Z^2\) such that
\begin{equation}\label{6}
  bu\equiv av\pmod p,\qquad bu\ne av,\qquad
  1\le |u|\le U,\qquad 1\le |v|\le V.
\end{equation}
We claim that
\begin{equation}\label{7}
  g(U,V)\ll \frac{UV}{p}+\frac{|a|V+|b|U}{p}.
  \end{equation}
Indeed, let \(U|b|\le V|a|\). By \eqref{6}, \(bu=av+kp\) for some \(k\in\mathbb Z\), and $1\le |k|\le 2|a|V p^{-1}$. Therefore,
\begin{multline*}
      g(U,V) \le \sum_{1\le |k|\le 2|a|V p^{-1}}\sum_{1\le |u|\le U}\delta_{|a|}(ub-kp)\le \frac{4|a|V}{p}\left(\frac{2U}{|a|}+1\right)  =8 \frac{UV}{p}+4\frac{|a|V}{p}.
\end{multline*}
Inequality \eqref{7} is proven.

Define
\[
  \alpha_0=1,\quad \alpha_k=2^{k-1}\frac{p}{A},  \quad  \beta_0=1,\quad \beta_n=2^{n-1}\frac{p}{B},
  \quad k,n\in\NN.
\]
Then
\begin{multline*}
    S_2\le
    \sum_{0\le k\le\log_2 A}
          \sum_{0\le n\le\log_2 B}
        \sum_{\alpha_k \le |u| <\alpha_{k+1}}\sum_{\beta_n \le |v| <\beta_{n+1+1}}
        \delta_p(bu-av)\min\left\{A,\frac{p}{2|u|}\right\}
                         \min\left\{B,\frac{p}{2|v|}\right\}
     \le{}
    \\
    {}\le
    \sum_{0\le k\le\log_2 A}
          \sum_{0\le n\le\log_2 B}
          \min\left\{A,\frac{p}{2\alpha_k}\right\}
          \min\left\{B,\frac{p}{2\beta_n}\right\}
          g(\alpha_{k+1},\beta_{n+1})= S_{00}+S_{01}+S_{10}+S_{11},
\end{multline*}
where \(S_{ij}\) is the sum over all pairs $(k,n)$ such that \(k=0\) for \(i=0\), \(k\ge1\) for \(i=1\), \(n=0\) for \(j=0\), and \(n\ge1\) for \(j=1\). Using \eqref{7}, we get
\begin{gather*}
  S_{00}\le AB\,g(\alpha_1,\beta_1)    =AB\,g\left(\frac{p}{A},\frac{p}{B}\right)       \ll p+A|a|+B|b|.
\\
      S_{10}\le\sum_{1\le k\le\log_2 A}    \frac{p}{2\alpha_k}\,B\,g\left(\alpha_{k+1},\frac{p}{B}\right)\ll
      \sum_k\left(p+\frac{B}{2\alpha_k}
          \left(|a|\frac{p}{B}+|b|\alpha_{k+1}\right)\right)    ={}
    \\
    {}=
    \sum_k\left(p+\frac{|a|A}{2^{k}}+|b|B\right)
     \ll p\ln p+|a|A+|b|B\ln p.
\end{gather*}
The sum $S_{01}$ is estimated in a similar way. Finally,
\begin{multline*}
  S_{11}  \le \sum_{1\le k\le\log_2 A}     \sum_{1\le n\le\log_2 B}
         \frac{g(\alpha_{k+1},\beta_{n+1})}{4\alpha_k\beta_n}\,p^2\ll\sum_{k,n}\left(p+p\left(\frac{|a|}{\alpha_{k+1}}
                               +\frac{|b|}{\beta_{n+1}}\right)\right)={}
                               \\
                               {}=
                               \sum_{k,n}\left(p+\frac{|a|A}{2^k}+\frac{|b|B}{2^n}\right) \ll p(\ln p)^2+(|a|A+|b|B)\ln p.
\end{multline*}
Thus, $S_2 \le S_{00}+ S_{01}+ S_{10}+ S_{11} \ll (A|a|+B|b|)\ln p+p(\ln p)^2$.
\end{proof}

Let's consider  the  Gauss sum
\[
  \tau(\chi)=\sum_{x\in\mathbb Z_p}\chi(x)e\left(\frac{x}{p}\right)
\]
Since $\chi\neq \chi_0$, then \(|\tau(\chi)|=p^{1/2}\). Using the expansion of \(\chi\) in additive characters
\[
  \chi(x)=\frac{1}{\tau(\overline{\chi})}   \sum_{n\in\ZZ_p}\overline{\chi}(n)e\left(\frac{nx}{p}\right),
\]
we have
$$
      W_\chi   =\frac{1}{\tau(\overline{\chi})}      \sum_{n\in\ZZ_p^*}\overline{\chi}(n)e\left(\frac{nc}{p}\right)      \sum_{x_0\le x<x_0+A}e\left(\frac{anx}{p}\right)
      \sum_{y_0\le y<y_0+B}e\left(\frac{bny}{p}\right).
$$
From last relation and Lemma~\ref{l3} it follows that
\begin{corollary}
\label{cor1}
The following bound holds
\begin{equation}
\label{8}
      W_\chi \ll    p^{-1/2}\max\{A|a|,B|b|\}\,\ln p+\frac{p^{1/2}}{|ab|}\,\ln p\,\min\{|a|A,|b|B\}
      + p^{1/2}(\ln p)^2.
\end{equation}
\end{corollary}

\begin{corollary}
\label{cor2}
Let \(u,v\in\ZZ\setminus\{0\}\), and $av\equiv bu\pmod p$, $\gcd(u,v)=1$. Then
\begin{gather}
      W_\chi\ll       \frac{AB}{(|u|A+|v|B)^{1/r}}    p^{(r+1)/(4r^2)}(\ln p)^{1/(4r)}      +p^{1/4}(\ln p)^{1/2}(AB)^{1/2}+{}
      \nonumber
                  \\
      {}+
      p^{-1/2}\max\{A|u|,B|v|\}\ln p+p^{1/2}(\ln p)^2,
      \label{9}
     \\
      W_\chi \ll    p^{-1/2}\max\{A|u|,B|v|\}\,\ln p+\frac{p^{1/2}}{|uv|}\,\ln p\,\min\{|u|A,|v|B\}    + p^{1/2}(\ln p)^2.
      \label{9.1}
  \end{gather}
\end{corollary}

\begin{proof}
By Lemma~\ref{l2} and Corollary~\ref{cor1}, we have $  |W|\ll \min\{W_1,W_2\}$, where \(W_1,W_2\) are the right-hand sides of \eqref{4} and \eqref{8}, respectively.
From the elementary inequality
$$
      \min\{\alpha+\beta,\gamma+\delta\}   \le \min\{\alpha+\beta+\delta,\gamma+\delta+\beta\}=\min\{\alpha,\gamma\}+\beta+\delta \le \sqrt{\alpha\gamma}+\beta+\delta    \quad(\alpha,\beta,\gamma,\delta>0),
$$
where $\alpha=\max\{|a|A,|b|B\}$, $\gamma=|ab|^{-1}\,p^{1/2}\ln p\min\{|a|A,|b|B\}$, it follows that
\begin{multline}
      W_\chi\ll      \frac{AB}{(|a|A+|b|B)^{1/r}}     p^{(r+1)/(4r^2)}\ln p  + p^{1/4}(\ln p)^{1/2}(AB)^{1/2} +{}
      \\
    {}+p^{-1/2}(|a|A+|b|B)\ln p+p^{1/2}(\ln p)^2.
\label{10}
\end{multline}
If $u v^{-1} \equiv a b^{-1} \pmod p$, then
\begin{multline*}
    W_\chi =\sum_{x,y}\chi(ax+by+c)=\chi(b)\sum_{x,y}\chi(ab^{-1}x+y+cb^{-1})={}
    \\
    {}=    \chi(b)\sum_{x,y}\chi(uv^{-1}x+y+cb^{-1})= \chi(b)\,\overline{\chi}(v)\sum_{x,y}\chi(ux+vy+cb^{-1}v).
\end{multline*}
The right side of \eqref{10} does not dependent on  $c$. Therefore, bound \eqref{10}  holds if \((a,b)\) is replaced by \((u,v)\). Relation \eqref{9} is proven.
Inequality \eqref{9.1} follows from \eqref{8}.
\end{proof}

\begin{proof}[Proof of the theorem]
Choose a pair \((u,v)\in\ZZ^2\setminus\{(0,0)\}\) satisfying \eqref{2}, \eqref{2.2} with \(|uv|=q=pM^{-1}\). Then
$$
    |u|A+|v|B\ge 2\sqrt{|uv|AB}  = 2 \frac{p^{1/2}(AB)^{1/2}}{M^{1/2}}, \quad  |u|A+|v|B \le 2(AB)^{1/2} p^{3/4} (\ln p)^{-1/2}.
$$
Substituting these inequalities into \eqref{9}, we have \eqref{3}.

Choose a pair \((u,v)\in\ZZ^2\setminus\{(0,0)\}\) satisfying \eqref{2}, \eqref{2.1} with \(|uv|=q_1=pM^{-1}_1\). Then
\begin{gather*}
 \max\{A |u|, B |v|\} \le \sqrt{AB p},
\\
\frac{p^{1/2}}{|uv|}\min\{A |u|, B |v|\}  \ln p \le \frac{p^{1/2}}{|uv|} \sqrt{AB |uv|} \ln p = (M_1 AB)^{1/2} \ln p.
\end{gather*}
Substituting these inequalities into \eqref{9.1}, we have \eqref{3.1}. This completes the proof of the theorem.
\end{proof}

\begin{lemma}
Let $c=0$. Then
\begin{equation}
    \sum_{a\in \ZZ_p^*} \sum_{\chi\neq \chi_0} |W_\chi|^2 =  AB (p-A)(p-B) + O(pAB (\ln p)^2) .
\label{low}
\end{equation}
\label{l4}
\end{lemma}
\begin{proof}
Without loss of generality we can assume that $b=1$. It's easy to check that
\begin{multline*}
    \sum_{\chi\neq \chi_0} |W_\chi|^2 = \sum_{x_0 \le x_1,x_2 < x_0+A}\sum_{y_0 \le y_1,y_2 < y_0+B} \sum_{\chi\neq \chi_0} \chi(ax_1 +y_1) \overline\chi(a x_2 + y_2),
    \\
    \sum_{\chi\neq \chi_0} \chi(ax_1 +y_1) \overline\chi(a x_2 + y_2) =
    \begin{cases}
    p-2 & \mbox{ if } a x_1 +y_1 \equiv ax_2 +y_2 \not\equiv 0 \pmod p
    \\
    0, & \mbox{ if } a x_1 +y_1 \equiv 0 \mbox{ or } a x_2 +y_2 \equiv 0
    \\
    -1 & \mbox{ otherwise}
    \end{cases}={}
    \\
    {}= (p-1)\delta_p(L_1 -L_2) - p \delta_p(L_1)\delta_p(L_2)+ \delta_p(L_1)+\delta_p(L_2)-1,
\end{multline*}
where $L_j = a x_j + y_j$, $j=1,2$. We have
\begin{gather*}
(p-1)\sum_{a\in \ZZ_p^*} \sum_{x_1,x_2,y_1,y_2}\delta_p(L_1 -L_2) = (p-1) \left(\vphantom{\sum}(p-1)AB + A(A-1)B(B-1)\right),
\\
\sum_{a\in \ZZ_p^*} \sum_{x_1,x_2,y_1,y_2}\delta_p(L_1) = AB \sum_{a,x_1,y_1} \delta_p(ax_1+y_1) = (AB)^2 = \sum_{a\in \ZZ_p^*} \sum_{x_1,x_2,y_1,y_2}\delta_p(L_2).
\end{gather*}
Besides, from \cite[Theorem 1]{Cochrane} it follows that
$$
    p\sum_{a\in \ZZ_p^*} \sum_{x_1,x_2,y_1,y_2}\delta_p(L_1)\delta_p(L_2) = p\sum_{x_1,x_2,y_1,y_2}\delta_p(x_1y_2 -x_2 y_1) = (AB)^2 +O(pAB (\ln p)^2).
$$
Therefore, the left part of \eqref{low} is equal to
\begin{multline*}
    (p-1)^2 AB +(p-1)AB (A-1)(B-1) +(AB)^2 - (p-1)(AB)^2 + O(pAB (\ln p)^2) ={}
    \\
    {}=    AB (p-A)(p-B) + O(pAB (\ln p)^2) .
\end{multline*}
\end{proof}

\renewcommand{\refname}{References}

\end{document}